\documentclass[11pt,letterpaper]{amsart}
\usepackage{lmodern,amssymb,mathtools,microtype,enumitem}
\usepackage[hidelinks,bookmarksnumbered]{hyperref}
\hypersetup{pdftitle={Hecke algebras of balanced types}}
\allowdisplaybreaks[1]
\setlist{leftmargin=*,itemsep=2pt,topsep=4pt}
\newtheorem{thm}{Theorem}[section]
\newtheorem{prop}[thm]{Proposition}
\newtheorem{lem}[thm]{Lemma}
\newtheorem{cor}[thm]{Corollary}
\theoremstyle{remark}
\newtheorem{rem}[thm]{Remark}
\newcommand{\C}{\mathbb C}
\newcommand{\R}{\mathbb R}
\newcommand{\Z}{\mathbb Z}
\newcommand{\cA}{\mathcal A}
\newcommand{\cL}{\mathcal L}
\newcommand{\cH}{\mathcal H}
\newcommand{\cN}{\mathcal N}

\newcommand{\walls}{\mathcal D}
\newcommand{\rel}{\mathcal D_{\mathrm{rel}}}
\newcommand{\aff}{\mathrm{aff}}
\newcommand{\Ind}{\operatorname{Ind}}
\newcommand{\cI}{\mathrm{c\text{-}Ind}}
\newcommand{\Stab}{\operatorname{Stab}}
\newcommand{\Hom}{\operatorname{Hom}}
\newcommand{\End}{\operatorname{End}}
\newcommand{\Irr}{\operatorname{Irr}}
\newcommand{\id}{\operatorname{id}}
\newcommand{\GL}{\mathrm{GL}}
\newcommand{\spt}{\mathfrak s}
\newcommand{\aM}{\mathfrak a_M^G}
\newcommand{\tA}{\widetilde{\mathcal A}}
\newcommand{\tL}{\widetilde{\mathcal L}}
\newcommand{\jm}{J_M^0}
\newcommand{\lm}{\lambda_M^0}
\newcommand{\fm}{F_{\bar x}^M}
\newcommand{\A}{\mathbf A}
\newcommand{\G}{\mathbf G}
\newcommand{\M}{\mathbf M}
\newcommand{\T}{\mathbf S}
\newcommand{\Supp}{\operatorname{supp}}
\newcommand{\pro}{\mathcal P}
\newcommand{\lineH}{\mathcal B}
\newcommand{\Waf}{W_{\aff}}
\newcommand{\Haf}{\cH(W_{\aff},S,q)}
\numberwithin{equation}{section}

\title[]{Hecke algebras of types}

\author[Sian Nie]{Sian Nie}
\address{Academy of Mathematics and Systems Science, Chinese Academy of Sciences, Beijing 100190, China}

\address{School of Mathematical Sciences, University of Chinese Academy of Sciences, Chinese Academy of Sciences, Beijing 100049, China}
\email{niesian@amss.ac.cn}

\begin{document}
\begin{abstract}
Let $G$ be the group of rational points of a connected reductive
group over a non-archimedean local field. In previous work, we construct types for Bernstein blocks of $G$ using cuspidal pairs. In this paper, We show the Hecke algebras of these types are isomorphic to twisted affine Hecke algebras.
\end{abstract}
\maketitle

\section{Introduction}\label{intro}
Let $k$ be a non-archimedean local field of residue characteristic
$p$, let $\G$ be a connected reductive $k$-group and put $G=\G(k)$.
By the Bernstein decomposition \cite{BD}, the category of smooth
complex representations of $G$ is a product of blocks indexed by
inertial classes $\spt=[M,\rho]_G$. Here $M=\M(k)$ is a rational
Levi subgroup of $G$ and $\rho$ is an irreducible supercuspidal
representation of $M$. We consider such pairs up to $G$-conjugation
and unramified twists.

An $\spt$-type in the sense of Bushnell and Kutzko \cite{BKcover}
is a pair $(J,\lambda)$ with $J$ compact open in $G$ and
$\lambda$ an irreducible representation of $J$ such that an
irreducible representation of $G$ belongs to the block precisely
when its restriction to $J$ contains $\lambda$.
The compact induction $\cI_J^G\lambda$ is then a compact projective
generator of the block. The functor $Y\mapsto\Hom_J(\lambda,Y)$
identifies the block with the category of right modules over
the Hecke algebra $\cH(G,J,\lambda)=\End_G(\cI_J^G\lambda)$,
with composition as multiplication.

\subsection{Main result}\label{intro:main}
In \cite{ET} we constructed
types of $G$ using cuspidal pairs. In this paper we compute the
Hecke algebras of these types.

Fix an inertial class $\spt=[M,\rho]_G$. We choose a cuspidal pair
for $M$ inducing $\rho$ and an associated compact $[M,\rho]_M$-type
as in \cite[Theorem~1.1 and Proposition~11.1]{ET}. The pair
determines a point in the reduced building of $M$. For any
generic point $x$ in the fiber above it, let $(S_x,\Lambda_x)$
be the neutral lift of the compact type
(see \S\S\ref{sec:sc}--\ref{sec:trans}).

\begin{thm}\label{thm:main}
The pair $(S_x,\Lambda_x)$ is an $\spt$-type and its Hecke
algebra is isomorphic to a twisted affine Hecke algebra
\begin{equation}\label{eq:main}
   \cH(G,S_x,\Lambda_x)\ \simeq\
           \C_{\mu}[\Omega]\ltimes\Haf .
\end{equation}
Here $\Waf$ is an affine Weyl group, possibly trivial, $\Omega$ is a subgroup of automorphisms of its based Coxeter system $(\Waf,S)$
preserving the parameters, and $\mu$ is a (unitary) $2$-cocycle $\mu$ on $\Omega$.
\end{thm}

\begin{rem}\label{rem:supercuspidal}
When $M=G$, we have $\Waf=1$, and \eqref{eq:main} reduces to the twisted group
algebra of a lattice whose rank is the split rank of the center
of $\G$ (see \S\ref{sec:sc}).
\end{rem}

\subsection{Earlier work}
The first example is the Hecke algebra of the trivial
representation of an Iwahori subgroup. For split semisimple
groups of adjoint type, Iwahori and Matsumoto \cite{IM}
described its basis and multiplication in terms of the affine
Weyl group and the stabilizer of an alcove. Morris \cite{Mor93}
computed the algebras attached to cuspidal representations of
finite reductive quotients inflated to parahoric subgroups.

Bushnell and Kutzko \cite{BK,BKsemi} computed the Hecke algebras
of their types for $\GL_n(k)$ in terms of affine Hecke algebras
of type $A$. For inner forms see S\'echerre and Stevens \cite{SS},
and for $\mathrm{SL}_n(k)$ see Goldberg and Roche \cite{GR}.
Roche \cite{Roche} treated principal series types for split
reductive groups under restrictions on $p$. For classical groups
in odd residue characteristic, Miyauchi and Stevens \cite{MiS}
determined the structure of the algebras of their covers for
maximal proper Levi subgroups.

Adler, Fintzen, Mishra and Ohara \cite{AFMO} developed an
axiomatic approach to the computation of Hecke algebras of types.
They obtained a presentation of the form \eqref{eq:main} and
applied it to depth-zero types
\cite[Theorems~3.10.10 and~5.3.6]{AFMO}. For tamely ramified
groups in odd residue characteristic, they identified the Hecke
algebras of the types of Kim and Yu \cite{KY} with depth-zero
Hecke algebras on twisted Levi subgroups
\cite[Theorem~4.3.11]{AFMOred} (See also \cite{Oh} for the case of tame supercuspidal types). If in addition $p$ does not
divide the order of the absolute Weyl group, every Bernstein
block is equivalent to a depth-zero block by \cite{FT} and
\cite[Theorem~4.5.2]{AFMOred}.

\subsection{Idea of the proof}\label{intro:idea}
The main new difficulty is to prove Proposition~\ref{prop:supp}
on exact intertwining support. For neutral lifts at any two generic
points of the fiber, we must show that every intertwining double
coset meets the normalizer of the Levi type. For self-intertwining,
Adler, Fintzen, Mishra and Ohara take the corresponding equality
as an axiom in their general theory \cite[Axiom~3.4.3]{AFMO}.

Using \cite[Proposition~6.1]{ET}, we deduce from an intertwiner
the existence of nonzero vectors fixed by a unipotent subgroup
determined by the direction of displacement. The key idea of Lemma~\ref{lem:directions}
is to use balance and convexity to choose such a vector whose
projection to the Levi type is nonzero and remains fixed by the
corresponding subgroup in the Levi. By terminality, the displacement
must lie along the fiber. Restriction to the Levi then identifies
the required normalizer.

For the construction and the relations we follow the strategy
of \cite[\S3]{AFMO}. We send the generators of the twisted
affine Hecke algebra to normalized operators obtained by transport
and averaging (Lemma~\ref{lem:move}). We determine the quadratic
relations one wall at a time and use uniqueness of normalization
to verify the braid and conjugation relations. The scalars in
products of operators for the chamber stabilizer define the twist.
By Proposition~\ref{prop:supp} and Lemma~\ref{lem:rel}, the images
of the standard basis span the distinct one-dimensional intertwining
spaces, each exactly once. Hence the homomorphism is bijective.

\smallskip\noindent
The paper is organzied as follows. In \S\ref{sec:sc} we treat supercuspidal blocks. In
\S\S\ref{sec:lift}--\ref{sec:trans} we recall the neutral lifts
and compare them at different points. We determine the support
in \S\ref{sec:support} and the parameters in \S\ref{sec:walls}.
We complete the proof in \S\ref{sec:pres}. In \S\ref{sec:examples}
we discuss rank one and the computation of the defining data.

\subsection*{Use of generative AI}
The author used ChatGPT
to explore strategies, check mathematical arguments, and assist with the drafting and editing of the
text, including the presentation of proofs. The author takes full responsibility for the final manuscript.

\section{The supercuspidal block}\label{sec:sc}
\subsection{Cuspidal pairs}\label{sec:pairs}
We recall the two fixed-vector conditions of \cite[\S1.1]{ET}.
For $x$ in the reduced Bruhat--Tits building $X$ of $G$ let
\[
 F_x=\Stab_G(x),\qquad K_x=\Stab_G(\widetilde x),\qquad
 N_x=G_{x,0+},
\]
where $\widetilde x$ is any lift to the enlarged building. Thus
$K_x$ is the compact open normal subgroup of $F_x$ on which
the central translation is zero. Write $C_x(s)=G_{x,s}$ for
$s>0$ and $B_x(s)=G_{x,s+}$ for $s\ge0$.

A direction at $x$ is the germ of a parametrized segment $x+ta$
in an apartment through $x$. Two germs are opposite if they can
be represented by $a,-a$ in a common apartment. In the chosen
apartment let $U_a$ be the unipotent radical defined by the roots
positive on $a$. For $\widetilde\sigma\in\Irr F_x$ choose an
irreducible constituent $\tau$ of $\widetilde\sigma|_{N_x}$.
We call $(x,\widetilde\sigma)$ a \emph{cuspidal pair} if the
following conditions hold.
\begin{enumerate}[label=\textnormal{(\roman*)}]
\item \emph{Balance.} At each $s>0$, every direction $a$ for which
$\tau^{C_x(s)\cap U_a}\ne0$ has an opposite $b$ for which
$\tau^{C_x(s)\cap U_b}\ne0$ at the same depth.
\item \emph{Terminality.} In every apartment through $x$ and for
every nonzero vector $a$ in its reduced translation space,
$\widetilde\sigma^{F_x\cap U_a}=0$.
\end{enumerate}
In (i) we say that the direction \emph{survives} at $C_x(s)$.
The opposite may depend on $s$. The test is independent of the
representative of the germ by \cite[Lemma~4.2]{ET}, and of the
constituent by conjugacy. In (ii) we use the full unipotent
fixer, which equals $K_x\cap U_a$.

Write $(\bar x,\widetilde\sigma)$ for the cuspidal pair in $M$
chosen in \S\ref{intro:main}. With a superscript $M$ to indicate
the ambient group, put
\[
 \fm=\Stab_M(\bar x),\qquad N_M=N_{\bar x}^M,\qquad
 \jm=K_{\bar x}^M=\fm\cap\ker\nu_M,
\]
where $\nu_M$ records the valuations of a basis of the
$k$-rational characters of $\M$. Thus $\jm$ fixes an enlarged
lift of $\bar x$. By construction
$\rho\simeq\cI_{\fm}^M\widetilde\sigma$, and the compact type
chosen in \S\ref{intro:main} is $(\jm,\lm)$ for an irreducible
constituent $\lm$ of $\widetilde\sigma|_{\jm}$.

We first prove Theorem~\ref{thm:main} for the ambient group $M$ itself.
By Schur's lemma $\End_M(\rho)=\C$. For a constituent $\tau$ of
$\widetilde\sigma|_{N_M}$ put $\widetilde J_\tau=\Stab_{\fm}[\tau]$.
By induction in stages we also have
$\rho\simeq\cI_{\widetilde J_\tau}^M\widetilde\sigma[\tau]$,
where $\widetilde\sigma[\tau]$ denotes the $\tau$-isotypic
space \cite[Theorem~1.1]{ET}. To describe a generator of
the entire block we pass from $\fm$ to its compact subgroup $\jm$.

\subsection{The compact type}
We recall the argument of \cite[Proposition~11.1]{ET}. Every unramified twist of $\rho$
contains $\lm$. Conversely, if $\pi\in\Irr M$ contains $\lm$, then
\[
             0\ne\Hom_{\jm}(\widetilde\sigma,\pi).
\]
This space is finite dimensional by admissibility. The action
$f\mapsto\pi(h)f\widetilde\sigma(h)^{-1}$ for $h\in\fm$ factors
through the abelian lattice $\fm/\jm$. Choose a simultaneous
eigenvector. Its character extends to $\nu_M(M)$ since
$\C^\times$ is divisible. Pulling back to $M$, we obtain an
unramified character $\chi$. By Frobenius reciprocity and
irreducibility we have $\pi\simeq\rho\otimes\chi$.

\subsection{Intertwining and the cocycle}
For a representation $\delta$ of a subgroup $D$ of $M$ put
\[
 I_M(\delta)=\{g\in M:\Hom_{D\cap{}^gD}({}^g\delta,\delta)\ne0\},
 \qquad {}^g\delta(gdg^{-1})=\delta(d).
\]
All $N_M$-constituents of $\lm$ are balanced by conjugacy.
Terminality descends to $\lm$ since unipotent radicals are in
$\ker\nu_M$. Suppose $g\in I_M(\lm)$ and $g\bar x\ne\bar x$.
Choose a nonzero block of an intertwiner from an irreducible
constituent at $g\bar x$ to one at $\bar x$, on the respective
positive-depth groups. By \cite[Proposition~6.1]{ET} in $M$
there is a common apartment such that, writing
$b=g\bar x-\bar x$, the block is nonzero on the source vectors
fixed by $N_{g\bar x}^M\cap U_b$. The original intertwiner is
nonzero on such a vector as well. Since
$\jm\cap U_b\subseteq N_{g\bar x}^M\cap U_b$ by
\cite[Lemma~3.2]{ET}, its image is fixed by $\jm\cap U_b$,
contrary to terminality. Therefore $g\in\fm$. By normality of
$\jm$ in $\fm$ we deduce that
\[
                      I_M(\lm)=\Stab_{\fm}[\lm].
\]

For a group $D$ and a normalized $2$-cocycle $\alpha$ we write
$\C_\alpha[D]$ for the twisted group algebra with basis $[u]$,
$u\in D$, and multiplication $[u][v]=\alpha(u,v)[uv]$.
Put $L_M=I_M(\lm)/\jm$. Each coset supports a one-dimensional
space of operators by Schur's lemma. Each nonzero operator on
that line is invertible, since it is the composite of translation
and an isomorphism of the inducing representations. Fix a
$\jm$-invariant Hermitian inner product on $\lm$. By Schur's
lemma we may scale each intertwining isomorphism to be unitary.
Since translation is unitary on compact induction, we obtain
unitary generators $A_u$ for $u\in L_M$, with $A_1=1$. Then
\[
       A_uA_v=\kappa(u,v)A_{uv},\qquad
       \cH(M,\jm,\lm)\simeq\C_\kappa[L_M].
\]
By associativity and unitarity, $\kappa$ is a normalized unitary
$2$-cocycle. Its class vanishes precisely when $\lm$ extends to
$I_M(\lm)$.
Indeed, for representatives $h_u$ and multiplicative choices of
operators, their values at $h_u$ act as the extension on the
representatives. The factor $h_uh_vh_{uv}^{-1}$ in $\jm$ acts by
$\lm$. Conversely we may use the values of an extension to choose
multiplicative generators, with the convention of \eqref{eq:mackey}.

Let $\A_M$ be the maximal split central torus of $\M$.
Via $\nu_M$ we have
$\nu_M(\A_M(k))\subseteq L_M\subseteq\nu_M(M)$ since the split
center stabilizes $\lm$. The first group is a full lattice of
finite index in the last, of rank $\dim\A_M$
\cite[\S2.1]{ET}. Thus $L_M$ is a lattice of the same rank.

When $M=G$, we have $N_x\subseteq\jm$ and both unipotent
radicals in the definition of the neutral lift are trivial.
Thus $(S_x,\Lambda_x)=(\jm,\lm)$.
To compare with \eqref{eq:W}, choose a maximal
$k$-split torus $\T$ of $\M$ whose apartment contains $\bar x$.
An element of $N_M(\T)$ preserves the fiber over $\bar x$ if and
only if it fixes $\bar x$. Thus $\cN=I_M(\lm)\cap N_M(\T)$.
By the pointwise fixer formula for $\{\bar x\}$ in
\cite[\S8.1]{ET}, we can write any $h\in I_M(\lm)$ as $h=jn$
with $j\in\jm$ and $n\in N_M(\T)$. Since $j$ stabilizes the
class of $\lm$, we have $n\in\cN$. Consequently
\[
 W=\cN/(\cN\cap\jm)\ \simeq\ I_M(\lm)/\jm=L_M .
\]
As in Remark~\ref{rem:supercuspidal}, the whole fiber is a single
chamber. Hence $\Omega=W$ and we may take $\mu=\kappa$ under
this identification. If $\Ind_J^{\jm}\lambda\simeq\lm$, then
$\cI_J^M\lambda\simeq\cI_{\jm}^M\lm$ by induction in stages.
This proves Theorem~\ref{thm:main} when $M=G$.

In rank one we can remove the
twist by taking integral powers of a single generator. When the
center is compact the algebra is $\C$. In particular this holds
for supercuspidal blocks of $\mathrm{Sp}_{2n}(k)$ also when $p=2$.

\section{Neutral lifts along a Levi apartment}\label{sec:lift}
The construction of \cite[\S8]{ET} makes sense for every Levi
subgroup. For the rest of the proof we take $M\ne G$.
We keep track of the central translations needed
in \S\ref{sec:support}. Choose $\T\subseteq\M$ maximal $k$-split
with $\bar x$ in its reduced $M$-apartment, and use a compatible
embedding of enlarged buildings. Write $\A$ for the maximal split
central torus of $\G$ and put $X_*(-)_\R=X_*(-)\otimes_\Z\R$.
We use the translation spaces of \cite[\S8]{ET},
\[
 \begin{aligned}
 E&=X_*(\T)_\R/X_*(\A)_\R, & V&=X_*(\A_M)_\R,\\
 \aM&=V/X_*(\A)_\R, & E_M&=E/\aM .
 \end{aligned}
\]
Denote the reduced and enlarged $G$-apartments of $\T$ by
$\cA$ and $\tA$. The translation spaces of the reduced
$G$- and $M$-apartments are $E$ and $E_M$, respectively.
If $\widetilde x_0\in\tA$ lies above $\bar x$ and $x_0$ is
its image in $\cA$, the enlarged fiber and its reduced image are
\[
             \tL=\widetilde x_0+V,\qquad \cL=x_0+\aM .
\]
We retain $\tL$ in the support calculation to distinguish
translations by the split center of $G$. For $x\in\tL$ we index
$F_x,K_x,N_x$ and the filtrations by the image of $x$ in $X$.

For a vector $b$ of $\tA$ let $P_b=M_bU_b$ be defined by the
nonnegative, zero and strictly positive root values on $b$,
respectively. For any subgroup $D$ write $D(b)=D\cap U_b$ and
$D[b]=D\cap M_b$. Call $a\in V$ regular if $M_a=M$. We write
$a\star b$ for the root signs of $a+\epsilon b$ for sufficiently
small $\epsilon>0$. These signs depend only on the images in $E$.
For $x\in\tL$ we have, by \cite[\S4.3]{MP} and
\cite[\S8.1]{ET},
\[
 \begin{aligned}
   K_x\cap M&=\jm, & N_x\cap M&=N_M,\\
   C_x(s)\cap M&=C_{\bar x}^M(s),&
   B_x(s)\cap M&=B_{\bar x}^M(s) \qquad(s>0).
 \end{aligned}
\]
For the first equality use equivariance of the enlarged embedding.
For the filtration identities we collect the factors of slope zero
on a regular $a$, including the toral factor, in an ordered
filtration product. These are precisely the Levi factors and are
independent of $x$ on $\tL$. Put $S_x=N_x\jm$. For $d\in V$
we have by
\cite[Lemma~3.1 and \S8.2]{ET}
\begin{equation}\label{eq:prod}
 S_x=S_x(-d)S_x[d]S_x(d),\qquad S_x(\pm d)=N_x(\pm d).
\end{equation}
Both orders are allowed, and $S_x[a]=\jm$ for regular $a$.
The same formulas hold with $S_x$ replaced throughout by $N_x$
and middle term $N_M$ for regular $a$.

\subsection{The lift and its fixed spaces}
The \emph{neutral lift} of $\lm$ is the unique irreducible
representation $\Lambda_x$ of $S_x$, up to isomorphism, such
that for every regular $a\in V$ we have
\[
     \Lambda_x^{S_x(a)}\simeq\lm\simeq\Lambda_x^{S_x(-a)}
                    \quad\text{as $\jm$-modules}.
\]
We recall the proof of \cite[Lemma~8.1 and Proposition~8.2]{ET}
since the two opposite projections enter the intertwining
calculation. For a compact group $D$ write $e_D$ for probability
averaging. Write $Y[\xi]$ for the $\xi$-isotypic subspace of
a smooth module $Y$. For any subgroup $Q$ acting on $Y$ we
use $Y[\xi]^Q$ to mean $Y[\xi]\cap Y^Q$.

Fix a regular $a$. Consider either of the groups $D=S_x,N_x$
with the product $D=D_-D_0D_+=D_+D_0D_-$ in \eqref{eq:prod},
where $D_\pm=D(\pm a)$ and $D_0=D[a]$. Suppose an irreducible
representation of $D$ has nonzero fixed spaces for both signs.
Equip it with an invariant Hermitian product. For $v$ fixed by
$D_+$ and $w$ fixed by $D_-$ we have
\[
           \langle d_-m d_+v,w\rangle=\langle mv,w\rangle
                \quad(d_\pm\in D_\pm,\ m\in D_0).
\]
Since any nonzero $v$ spans the representation under $D$, the
annihilator of its $D_0$-span in the opposite space is zero.
Reversing signs, we deduce that the pairing is perfect and that
each fixed space is irreducible over $D_0$. By opposite projection
we identify the two spaces. Uniqueness of the irreducible lift
of a prescribed $D_0$-module follows from the same coefficient
identity and orthogonality.

For existence, pull back a nonzero matrix coefficient of the
prescribed module along $d_-m d_+\mapsto m$. This locally
constant function factors through a finite quotient. Its
irreducible coefficient components remain left $D_-$-invariant
and right $D_+$-invariant. On restriction to $D_0$ their sum
is the chosen coefficient, so at least one component has the
required fixed module. In particular, for $D=S_x$ we have
\begin{equation}\label{eq:av}
 e_{S_x(a)}e_{S_x(-a)}Y[\lm]=(Y[\Lambda_x])^{S_x(a)} .
\end{equation}
Indeed, on each irreducible summand both averages commute
with $\jm$ and their product vanishes unless both signs occur.
When they do, we use the isomorphism by opposite projection.

The lift is independent of the regular chamber. For adjacent
$a,a'$ and $d$ in their common open face, put
$B=S_x[d]\cap U_{-a}$. Then
$S_x(-a)=S_x(-d)B$ and $S_x(a')=S_x(d)B$.
Opposite projection at $d$ is an $S_x[d]$-isomorphism because
both fixed spaces are nonzero by inclusion. By taking $B$-invariants
we identify the fixed spaces for $-a$ and $a'$ over $\jm$.
Reverse signs and follow a gallery to prove the assertion.
We call an irreducible representation with both signs of fixed
vectors \emph{neutral at $a$}. We use this terminology also for
singular directions, with the corresponding middle group.

\subsection{Balance on the whole fiber}
For a constituent $\beta\in\Irr N_x$ we test balance as in
\S\ref{sec:pairs}. We represent a germ by $(m,b)$, where
$m\in F_x$ transports the reference apartment to one through $x$
and $b$ is a vector in the reference apartment. At the cut
$C_x(s)$ survival means $\beta^{C_x(s)\cap{}^m U_b}\ne0$.
For small positive $s$ this is the test at $N_x$. We recall
the argument of \cite[Proposition~8.3]{ET}.

\begin{lem}\label{lem:balance}
If $\xi\in\Irr N_M$ is balanced in $M$, its neutral lift
$\beta$ to $N_x$ is balanced in $G$ at every $x\in\tL$.
Every constituent of $\Lambda_x|_{N_x}$ is such a lift.
\end{lem}
\begin{proof}
Fix regular $a\in V$, and abbreviate $C=C_x(s)$, $N=N_x$,
$Z=F_x\cap M$. For $m\in Z$ put $B=C\cap M\cap{}^m U_b$.
For the refined signs we claim that
\[
 \beta^{C\cap{}^m U_{a\star b}}\ne0
       \quad\Longleftrightarrow\quad \xi^B\ne0 .
\]
Indeed, the group on the left is $C(a)B$. The reverse implication
follows from $\beta^{N(a)}\simeq\xi$. For $0\ne w\in\beta^{C(a)B}$,
by irreducibility and $N=N(-a)N_MN(a)$ we can choose $u\in N(a)$ with
$e_{N(-a)}\beta(u)w\ne0$. For $b_0\in B$ the commutator
$u^{-1}b_0ub_0^{-1}$ lies in $C(a)$ by normality of $C$ in $N$
and $b_0\in M$. Thus the projected vector is still $B$-fixed,
as $B$ normalizes $N(-a)$. We deduce $\xi^B\ne0$ by identifying
$\beta^{N(-a)}$ with $\xi$.

Descend through the positive jumps from a cut in the kernel.
If opposition holds at $B_x(s)$, the surviving germs at $C_x(s)$
form a convex family by \cite[Proposition~5.5]{ET}. Both signs of $a$
survive, so in any frame $m\in Z$ survival of $b$ is equivalent
to that of $a\star b$ by convexity, adding $-a$ for the reverse
direction. By \cite[Lemma~5.6]{ET}, it suffices to find for a
surviving $(m,b)$ an opposite $(mu,-b)$ with $u\in Z\cap U_b$.
Here $m$ fixes $\bar x$ in the reduced $M$-building, since it
moves the enlarged point by a central vector of $G$. Moreover
$Z\cap U_b$ is exactly the reduced Levi fixer in $M\cap U_b$,
since these unipotents have zero translation. By the displayed equivalence,
Levi balance and the description of opposites in
\cite[Lemma~4.2]{ET}, we can now choose $u$ as required. For a zero Levi direction
take $u=1$. Balance follows by induction.

For the last assertion the projections for the two signs act
inside each $N_x$-isotypic summand. In fact $S_x(\pm a)=N_x(\pm a)$.
Opposite averaging on $\Lambda_x$ is nonzero, so some constituent
has both signs. Its positive fixed module is a constituent of
$\lm|_{N_M}$. The other constituents are conjugate by $\jm$,
which normalizes the two signed groups. All are therefore neutral
lifts of balanced constituents.
\end{proof}

\section{Transport and Jacquet restriction}\label{sec:trans}
\subsection{The affine hyperplanes}
On $\tL$ take the arrangement $\walls$ of zero sets of the
nonconstant affine root functions entering the filtration at
depth zero, keeping both gradients on a multipliable ray
\cite[\S9]{ET}. We include their translates by the apartment
normalizers preserving $\tL$. To see local finiteness, start
with the finitely many levels meeting a compact fundamental
parallelepiped for the translations by $\A_M(k)$ and its small
neighborhood. Extend by these translations and the finitely many
remaining cosets of the affine normalizer image on $\tL$.
Each gradient is integral on the cocharacter lattice, so its
translated levels form a discrete set. The comparisons of root
subgroups follow by equivariance. Finiteness of the
cosets also follows from the argument in \S\ref{sec:support}.
We call points off $\walls$ generic. The groups $N_x,S_x$ and
the class of $\Lambda_x$ are constant on each chamber. For
generic $x$, the pair $(S_x,\Lambda_x)$ is the pair denoted by
$(K,\Lambda)$ in \cite[\S11.2]{ET}.

\subsection{Comparison with the Jacquet module}
For a parabolic $P=MU$ let $i_P^G,r_P$ denote normalized
parabolic induction and Jacquet restriction. The projection
$j_P:Y\to Y_U$ is equivariant for compact subgroups of $M$
also after normalization. We recall \cite[Corollary~9.3 and
\S11.2]{ET} in a form that specifies the transport on fixed spaces.

\begin{prop}\label{prop:Jac}
For generic $x\in\tL$, regular $a\in V$ and any smooth
$G$-module $Y$, choose an identification
$\lm\simeq\Lambda_x^{S_x(a)}$. By restriction to this fixed space
and composition with $j_{P_a}$ we obtain a natural isomorphism
\begin{equation}\label{eq:jac}
 \Hom_{S_x}(\Lambda_x,Y)\ \xrightarrow{\ \sim\ }\
              \Hom_{\jm}(\lm,r_{P_a}Y).
\end{equation}
\end{prop}
\begin{proof}
We record the wall argument from \cite[\S9]{ET}. On the line $x+ta$ put
$A_t=N_{x+ta}(a)$ and $Q_t=N_{x+ta}(-a)$.
We show that averaging on the larger positive group transports
$e_{A_t}e_{Q_t}Y[\lm]$ isomorphically to its counterpart on
the next interval. At a wall point $h$ set
\[
 N=N_h,\quad A=N(a),\quad D=N(-a),\qquad B=K_h(a),\quad Q=K_h(-a).
\]
On the left and right intervals the pairs $(A_t,Q_t)$ are
$(A,Q)$ and $(B,D)$, respectively. These are precisely the
strict and weak root bounds, also for simultaneous changes.

First replace $Y[\lm]$ by $Y[\xi]$ for a constituent
$\xi$ of $\lm|_{N_M}$. Let $\beta$ be its neutral lift to $N$,
$V_\beta=Y[\beta]$, $I=\Stab_{K_h}[\beta]$, $I_+=I\cap B$ and
$I_-=I\cap Q$. There is a commutative diagram
\[
\begin{array}{ccc}
 V_\beta^{I_-}&\xrightarrow{\ e_{I_+}\ }&V_\beta^{I_+}\\
 \downarrow\scriptstyle e_A&&\downarrow\scriptstyle e_B\\
 e_Ae_QY[\xi]&\xrightarrow{\ e_B\ }&e_Be_DY[\xi].
\end{array}
\]
The top map is an isomorphism by Lemma~\ref{lem:balance}
and \cite[Proposition~7.4]{ET}, since both signs of $a$ survive
and have the same vanishing roots. Indeed $Y$ restricted to $K_h$ is
a direct sum of irreducibles. On each summand containing $\beta$,
its $\beta$-isotypic subspace is the compact inertia module
of \cite[\S6.1]{ET} and the top map is the corresponding
opposite projection. The assertion follows by taking direct sums.

For clarity let $p_\beta$ denote that isotypic projector. On
$Y[\xi]^Q$ we have $e_A=e_Ap_\beta$ by \eqref{eq:av} for $N$,
since $D\subset Q$. Moreover $p_\beta Y[\xi]^Q\subset V_\beta^{I_-}$.
For $z\in V_\beta^{I_-}$ one has $z\in Y[\xi]$ and
$p_\beta e_Qz=[Q:I_-]^{-1}z$ since the other cosets move the
isotypic summand. Thus the left vertical map is surjective.
Injectivity follows by opposite projection from the $D$- to the
$A$-invariants on $\beta$.
On the right use
\[
  e_Be_DY[\xi]=e_B e_Ae_DY[\xi]=e_B V_\beta^A
             =e_B V_\beta^{I_+}
\]
and $p_\beta e_Bz=[B:I_+]^{-1}z$ on $V_\beta^{I_+}$.
Commutativity follows from $e_Be_A=e_B=e_Be_{I_+}$.
Summing the bottom isomorphisms over the distinct $\xi$ and
projecting to the $\lm$-isotypic part, we obtain the desired
isomorphism, since all four averages commute with $\jm$.

As $t\to+\infty$, $A_t$ increases to $U_a$ and $Q_t$ shrinks
to $1$. The composite along any finite forward segment ending
off the walls is $e_{A_t}$ and preserves Jacquet classes.
A vector representing zero in coinvariants is a finite sum of
differences by elements of $U_a$, hence is killed by some $e_{A_t}$.
We deduce injectivity on the initial space. A Jacquet class
in the $\lm$-isotypic part lifts by averaging to $y\in Y[\lm]$.
For large $t$, $Q_t$ fixes $y$, so $e_{A_t}e_{Q_t}y$ represents
the class and can be transported back. Apply \eqref{eq:av} and
then $\Hom_{\jm}(\lm,-)$ to obtain \eqref{eq:jac}.
\end{proof}

We deduce the type assertion of Theorem~\ref{thm:main} as
in \cite[Proposition~11.2]{ET}.
Write $\Supp_{\rm inert}(\pi)$ for the inertial class of the
cuspidal support of $\pi\in\Irr G$.
For $\pi$ with $\Supp_{\rm inert}(\pi)=[M,\rho]_G$
choose an embedding
$\pi\hookrightarrow i_P^G(\rho\otimes\chi)$ for a suitable
parabolic with Levi $M$ and unramified $\chi$
\cite[\S\S2.5 and~2.9]{BZ}. Then $r_P\pi$ surjects onto
$\rho\otimes\chi$. By exactness of compact isotypic projection
and \eqref{eq:jac}, we deduce that $\Lambda_x$ occurs in $\pi$.
Conversely, if
$\Lambda_x$ occurs, $r_P\pi$ contains $\lm$. A simple quotient of
the submodule generated by one copy of $\lm$ contains that copy,
and is an unramified twist of $\rho$ by \S\ref{sec:sc}.
To identify the support, embed $\pi$ in $i_Q^G\sigma'$ with $\sigma'$
supercuspidal on a Levi $M'$ of $Q$. Apply the exact functor
$r_P$ and the geometric lemma \cite[\S2.12]{BZ}. A filtration piece
contributing this supercuspidal subquotient cannot involve a proper
Jacquet module of $\sigma'$ or induction from a proper Levi of $M$.
Thus it comes from an element carrying $M'$ onto $M$ and $\sigma'$
to that twist of $\rho$. Hence $\Supp_{\rm inert}(\pi)=[M,\rho]_G$.

\subsection{The support of the transport}
Put $\pro_x=\cI_{S_x}^G\Lambda_x$. We follow the convention of
\cite[\S14]{ET}. By Mackey decomposition
the summand at $S_y g S_x$ of $\Hom_G(\pro_x,\pro_y)$ is
\begin{equation}\label{eq:mackey}
       \Hom_{S_y\cap{}^g S_x}({}^g\Lambda_x,\Lambda_y).
\end{equation}
More precisely, write $i_x$ for the inducing copy in $\pro_x$.
In the section model $f(hk)=\Lambda_y(k)^{-1}f(h)$ the kernel of
$T\colon\pro_x\to\pro_y$ is
$\Phi_T(g)v=(T i_x(v))(g^{-1})$. Supports multiply in
the order of composition, with the left factor applied last.

\begin{lem}\label{lem:move}
For generic $x,y$ there is an isomorphism
$E_{y,x}:\pro_x\to\pro_y$ supported on $S_y S_x$.
\end{lem}
\begin{proof}
Choose a regular $a$ refining the signs of $y-x$ on nonzero
restrictions to $V$. Thus
$S_x(a)\subseteq S_y(a)$ and $S_y(-a)\subseteq S_x(-a)$.
The natural map $\Hom_G(\pro_x,Y)\to\Hom_G(\pro_y,Y)$
defined by \eqref{eq:jac} for this common choice of $a$ is
represented by an isomorphism $\pro_y\to\pro_x$. On the positive
fixed spaces we average over $S_y(a)$. Indeed, a vector of
$(Y[\Lambda_x])^{S_x(a)}$ is $e_{S_x(a)}v$ with
$v\in Y[\lm]^{S_x(-a)}$ by \eqref{eq:av}. Its average is
$e_{S_y(a)}v\in(Y[\Lambda_y])^{S_y(a)}$ and represents the same
Jacquet class.

Take $Y=\pro_x$ and the identity map. The original inducing
copy is supported on $S_x$. Its averaged vectors and all their
$S_y$-translates are supported as sections on $S_yS_x$.
They contain the image of the inducing space of $\pro_y$, since
the positive fixed space generates $\Lambda_y$. By our inverse
evaluation convention the representing isomorphism has support
$S_xS_y$. Interchanging $x,y$, we obtain the asserted map.
The independently constructed $E_{x,y}$ need not be the inverse
of $E_{y,x}$.
\end{proof}

\section{Intertwining and the relative normalizer}\label{sec:support}
We pass from fixed vectors of the lift to those of the Levi type
and compute the intertwining spaces by restriction. We also
prove invertibility by a compact group argument. Both steps are
independent of the Jacquet isomorphism of \S\ref{sec:trans}.

\subsection{Terminality in the Levi}
Write $N=N_x$. By terminality in the reference apartment we have
\begin{equation}\label{eq:terminal}
                  (\lm)^{\jm\cap U_b}\ne0
                  \quad\Longrightarrow\quad b\in V .
\end{equation}
Indeed, $M\cap U_b$ is the unipotent radical in $M$ defined by
the image of $b$ modulo $V$. Its unipotents have zero translation
in the enlarged $M$-building, so its intersections with $\fm$ and
$\jm$ agree.

For generic $x\in\tL$ we have
\[
           F_x\cap U_d=S_x\cap U_d
           \qquad\text{for every vector $d$ of $\tA$.}
\]
To see this, order the weak root factors of $F_x\cap U_d$.
Those in $M$ lie in $\jm$. On any other ray the gradient is
nonzero on $V$. Genericity excludes equality at the zero cut
for every contributing affine level, including both gradients
on a multipliable ray. Thus those factors lie in $N$. Conversely
$S_x\subseteq K_x\subseteq F_x$. This argument does not require
$S_x=K_x$.

\begin{lem}[Surviving directions]\label{lem:directions}
If $x$ is generic and $\Lambda_x^{S_x\cap U_b}\ne0$ in the reference
apartment, then $b\in V$.
\end{lem}
\begin{proof}
Suppose $b\notin V$ and fix a regular $a\in V$. Choose
$0\ne w\in\Lambda_x^{S_x\cap U_b}$. By semisimplicity on $N$ there
is an $N$-map $p:\Lambda_x\to\beta$ to an irreducible constituent
with $p(w)\ne0$.

\smallskip\noindent\emph{Choosing a constituent with both signs.}
Since $p(w)$ is fixed by $N(b)$, the direction $b$ survives at
$N$ for $\beta$. By Lemma~\ref{lem:balance}, opposition holds at
this cut. By the description of opposites in
\cite[Lemma~4.2]{ET}, we may choose $u\in F_x\cap U_b$ such that
\mbox{$\beta^{{}^u N(-b)}\ne0$}. By the equality above $u\in S_x\cap U_b$,
so $\Lambda_x(u)w=w$. On the same target vector space put
\[
  \beta'(n)=\beta(unu^{-1}),\qquad p'=p\Lambda_x(u).
\]
Here $u$ normalizes $N$, and $p'\Lambda_x(n)=\beta'(n)p'$.
Thus $\beta'$ is again a constituent, with $p'(w)=p(w)\ne0$.
The vector $p'(w)$ is fixed by $N(b)$, and
$(\beta')^{N(-b)}=\beta^{{}^u N(-b)}\ne0$.
Thus $\beta'$ is neutral at $b$. Relabel $\beta',p'$ as $\beta,p$.

Every constituent is neutral at $a$ by Lemma~\ref{lem:balance}.
Its surviving family is convex at $N$ by descending through the
jumps using balance and \cite[Proposition~5.5]{ET}, starting
at a cut acting trivially. Apply convexity in this one frame to
$b,a$ and to $-b,-a$. For $c=b+\epsilon a$ with $\epsilon>0$
sufficiently small, $\beta$ is therefore neutral at $c$ as well.
We have $N(b)\subseteq N(c)$, and a root vanishes at $c$ exactly
when it vanishes at both $b$ and $a$.

\smallskip\noindent\emph{Keeping the Levi invariants.}
Put $H=\jm\cap U_b$ and $L=\Lambda_x^H\cap\Lambda_x^{N(b)}$.
Then $p(L)$ contains $p(w)\ne0$. For $m\in N[b]$ and $h\in H$,
\[
                 m^{-1}hmh^{-1}\in N\cap U_b=N(b).
\]
Indeed $h$ normalizes $N$ and $m$ normalizes $U_b$. As $m$ also
normalizes $N(b)$, we deduce that $L$ is $N[b]$-stable. Hence
$p(L)$ is a nonzero $N[b]$-submodule of $\beta^{N(b)}$. By
neutrality at $b$ this latter module is irreducible
(\cite[Lemma~5.2]{ET}), so
\[
                       p(L)=\beta^{N(b)} .
\]
There is no need for $p$ to intertwine the action of $H$.
Choose $0\ne z\in\beta^{N(c)}\subseteq\beta^{N(b)}$ and lift
it to $v\in L$ with $p(v)=z$.

\smallskip\noindent\emph{A single projection.}
We claim $e_{N(a)}z\ne0$. In the factorization of $N(a)$ by
the signs of $c$ the middle group is trivial, since no root
positive on $a$ vanishes at $c$. Thus every $r\in N(a)$ can
be written $r=r_-r_+$ with $r_\pm\in N(\pm c)$
by \cite[Lemma~3.1]{ET}. Since $r_+$ fixes $z$,
$e_{N(-c)}\beta(r)z=e_{N(-c)}z$. Integrating over $r$, we obtain
\[
             e_{N(-c)}e_{N(a)}z=e_{N(-c)}z\ne0 .
\]
The inequality follows from the perfect pairing of the opposite
fixed spaces at $c$. The identity holds on the chosen vector
and uses no commutation of the averages. Thus
$p(e_{N(a)}v)=e_{N(a)}z\ne0$. Since $H\subseteq \jm$
normalizes $N(a)$, the vector $e_{N(a)}v$ is still $H$-fixed.
But $\Lambda_x^{N(a)}=\Lambda_x^{S_x(a)}\simeq\lm$ over $\jm$.
This contradicts \eqref{eq:terminal}.
\end{proof}

\subsection{Apartments and the choice of points}
For any generic $x\in\tL$, $S_x$ acts transitively on the
apartments through $x$. Indeed the reduced fixer $F_x$ acts
transitively on apartments through the reduced point. By the
pointwise fixer formula \cite[(16) and Proposition~3.2]{MS},
an element carrying the reference apartment to another such apartment
can be written as a product of weak unipotent fixers followed
by an apartment normalizer. Discarding the last factor leaves
the same image apartment. All remaining factors belong to $S_x$
by the equality preceding Lemma~\ref{lem:directions}, and have
zero central translation. Hence we have transitivity for
the enlarged apartments as well.

\subsection{The group acting on the fiber}
Let $\Gamma$ be the affine image of $N_G(\T)$ on $\tA$.
It has finite linear part and a lattice of translations, coming
from $Z_G(\T)$ with maximal split central torus $\T$. In particular
it is countable. We can choose a point $x$ in any open chamber of
$\walls$ such that, for every $\gamma\in\Gamma$,
\begin{equation}\label{eq:vg}
 \gamma x\in\tL\ \Longrightarrow\ \gamma\tL=\tL,\qquad
 \gamma x=x\ \Longrightarrow\ \gamma|_{\tL}=\id .
\end{equation}
Indeed, exclude the proper intersections $\tL\cap\gamma^{-1}\tL$
and the proper fixed loci $\tL\cap\operatorname{Fix}(\gamma)$.
This countable union of proper affine subspaces has empty interior.
The conditions are invariant under the stabilizer of $\tL$ in
$\Gamma$. Moving within the chamber changes neither $S_x$ nor
the isomorphism class of $\Lambda_x$.

Let $\cN_0=\{n\in N_G(\T):n\tL=\tL\}$. The linear part of any
$n\in\cN_0$ preserves $V$, so it preserves the split subtorus
$\A_M$ and normalizes $M=Z_G(\A_M)$. In particular
\[
    {}^n \jm={}^n(K_x\cap M)=K_{nx}\cap M=\jm,\qquad
    {}^n S_x=S_{nx}.
\]
An element acting trivially on $\tL$ centralizes $\A_M$,
since the linear part fixes the cocharacters of $\A_M$ pointwise.
It thus lies in $M$ and, since it fixes $x$ in the enlarged
apartment, in $\jm$. Conversely $\jm$ fixes the whole fiber
pointwise. Put
\begin{equation}\label{eq:W}
 \cN=\{n\in\cN_0:{}^n\lm\simeq\lm\},\qquad
 W=\cN/(\cN\cap \jm).
\end{equation}
This quotient acts faithfully on $\tL$. Its translation subgroup
contains the full lattice from $\A_M(k)$ and embeds in $\fm/\jm$.
Indeed a translation on $\tL$ fixes $V$ linearly, so has a
representative in $M$ preserving the fiber. The linear part is
finite, hence the indicated full lattice has finite index in $W$.
This argument applies also to the image of $\cN_0$.
Fix a $W$-invariant Euclidean metric on the fiber and choose
representatives $n_w$ with $n_1=1$.

\subsection{The support theorem}
The following description of the support holds simultaneously
for any two generic points of the fiber.

\begin{prop}[Exact support]\label{prop:supp}
For generic $x,y\in\tL$ let $\lineH_{y,x}(w)$ be the space of
$G$-maps $\pro_x\to\pro_y$ supported on $S_y n_w S_x$ in the
convention of \eqref{eq:mackey}. Then
\[
  \Hom_G(\pro_x,\pro_y)=\bigoplus_{w\in W}\lineH_{y,x}(w).
\]
The indicated double cosets are distinct, each summand is
one-dimensional, and every nonzero operator in it is an isomorphism.
\end{prop}
\begin{proof}
We may move $x,y$ independently within their chambers to satisfy
\eqref{eq:vg}. Indeed this changes neither the double cosets nor
their intertwining spaces, up to applying fixed isomorphisms of
the inducing representations. We prove the support and
dimension assertions first.

\smallskip\noindent\emph{The displacement of an intertwiner.}
Let $0\ne T\in\Hom_{S_y\cap{}^gS_x}({}^g\Lambda_x,\Lambda_y)$.
Write $p=gx$ in the enlarged building. If the reduced points of
$p$ and $y$ coincide then $p-y$ is a central translation, so
$p\in\tL$. In this case take $k=1$ below.

Otherwise choose an irreducible $N_p$-summand $\tau_p$ of
$ {}^g\Lambda_x$, with inclusion $i$, and an irreducible
$N_y$-summand $\tau_y$ of $\Lambda_y$, with equivariant projection
$r$, such that $T_0=rTi\ne0$. Such a block exists by semisimplicity.
It intertwines over $N_y\cap N_p$, and both positive types are
balanced by Lemma~\ref{lem:balance} and equivariance. By
\cite[Proposition~6.1]{ET} applied to these positive types,
in some common apartment, writing $b=p-y$, there is
$v\in\tau_p^{N_p(b)}$ with $T_0v\ne0$. The reduced apartment
lifts to an enlarged apartment containing both points. Adding
the central part of $b$ does not change $U_b$.

Now $Ti(v)\ne0$. By the segment bounds of
\cite[Lemma~3.2]{ET} at the two distinct reduced points we have
\[
       S_y(b)\subseteq F_y\cap U_b\subseteq N_p(b)
                      \subseteq{}^g S_x .
\]
Thus for every $h\in S_y(b)$ the \emph{original} intertwiner
satisfies
\[
      \Lambda_y(h)Ti(v)=T\,{}^g\Lambda_x(h)i(v)=Ti(v).
\]
The projection $r$ need only be $N_y$-equivariant.
Carry this apartment to $\tA$ by $k\in S_y$, using the apartment
transitivity proved above. The transported vector
$\Lambda_y(k)Ti(v)$ is fixed by $S_y\cap U_{kp-y}$ in the reference
apartment. By Lemma~\ref{lem:directions} we have $kp-y\in V$.
Thus in both cases $kgx\in\tL$.

The apartment $g^{-1}k^{-1}\tA$ contains $x$. Choose $k'\in S_x$
taking $\tA$ to this apartment. Then $n=kgk'\in N_G(\T)$ and
$nx=kgx\in\tL$. By \eqref{eq:vg} at $x$ we deduce $n\in\cN_0$.
Conjugating the intersection by $k$, we obtain the nonzero
intertwiner $\Lambda_y(k)T\Lambda_x(k')$ at $n$.

\smallskip\noindent\emph{Restriction to the Levi.}
For any $n\in\cN_0$ set $z=nx$, $\sigma_z={}^n\Lambda_x$,
$\sigma_y=\Lambda_y$ and $D=S_y\cap S_z$. Choose $a\in V$
regular, preserving every strict root sign of $z-y$. On roots
tied at the two points the bounds agree. Hence
\[
 S_y(a)\subseteq S_z(a),\qquad S_z(-a)\subseteq S_y(-a),
 \qquad D=S_z(-a) \jm S_y(a).
\]
For the last equality factor in both groups by \eqref{eq:prod}.
The factors of a common element agree by uniqueness in
$U_{-a} M U_a$. This also treats $z=y$ and purely central
displacements.

Write $E_z^\pm=\sigma_z^{S_z(\pm a)}$ and $E_y^\pm=\sigma_y^{S_y(\pm a)}$,
using $z,y$ as source and target labels even when the points coincide.
By chamber independence, applied at $x$ to the inverse linear
image of $a$ under $n$, $E_z^\pm\simeq{}^n\lm$ and
$E_y^\pm\simeq\lm$ over $\jm$. We claim that the restriction map
is an isomorphism
\begin{equation}\label{eq:restriction}
 \Hom_D(\sigma_z,\sigma_y)\ \xrightarrow{\ \sim\ }\
              \Hom_{\jm}(E_z^+,E_y^+).
\end{equation}
A $D$-map sends $E_z^+$ into $E_y^+$ since $S_y(a)$ lies
in $D$ and in $S_z(a)$. The $S_z(-a)$-span of $E_z^+$ is all of $\sigma_z$ by
\eqref{eq:prod} and irreducibility, so restriction is injective.
Likewise $S_y(a)$ translates of $E_y^-$ span $\sigma_y$.

For surjectivity take $C:E_z^+\to E_y^+$ on the right. Equip
the two representations with invariant Hermitian products.
For each $t\in E_y^-$ there is $t'\in E_z^-$ with
$\langle Cv,t\rangle_y=\langle v,t'\rangle_z$ for all $v\in E_z^+$,
by the perfect pairing of $E_z^+$ and $E_z^-$.
For $d=d_-m d_+\in D$ in the displayed order we have
\[
 \langle\sigma_y(d)Cv,t\rangle_y
   =\langle C\sigma_z(m)v,t\rangle_y
   =\langle\sigma_z(d)v,t'\rangle_z .
\]
Indeed $d_+$ fixes $v,Cv$ and $d_-$ fixes $t,t'$.
It follows that the prescription
$\sigma_z(d)v\mapsto\sigma_y(d)Cv$ respects all linear relations.
To see this, test a proposed image relation against
$\sigma_y(d_0)t$ for arbitrary $d_0\in D$, using the identity
with $d_0^{-1}d$ in place of $d$. These test vectors span
$\sigma_y$. We have thus constructed the required $D$-map,
proving \eqref{eq:restriction}. By Schur's lemma we obtain
dimension one for $n\in\cN$ and zero otherwise.

\smallskip\noindent\emph{Separation of the double cosets.}
If $S_y n_w S_x=S_y n_{w'}S_x$, then $p'=k p$ for some
$k\in S_y$, where now $p=n_wx$ and $p'=n_{w'}x$ lie in $\tL$.
The group $S_y$ fixes a neighborhood of $y$ in $\tL$ pointwise.
Indeed $\jm$ fixes the fiber and $N_{y'}=N_y$ for all sufficiently
nearby $y'\in\tL$ by genericity. The element $k$ takes the
parametrized segment $[y,p]$ to $[y,p']$. For sufficiently
small $t>0$ we therefore have
\[
       y+t(p'-y)=k\bigl(y+t(p-y)\bigr)=y+t(p-y).
\]
Thus $p=p'$. By \eqref{eq:vg} at $x$, $n_{w'}^{-1}n_w$ acts
trivially on $\tL$, whence $w=w'$. This also works for a
constant segment. By Mackey decomposition we have now proved all the assertions
except invertibility.

\smallskip\noindent\emph{Invertibility.}
For $w\in W$, by uniqueness of the neutral lift we may choose an isomorphism
$A_w:{}^{n_w}\Lambda_x\to\Lambda_{wx}$. The formula
\[
 U_{w,x}:\pro_x\to\pro_{wx},\qquad
                   (U_{w,x}f)(h)=A_w f(hn_w)
\]
defines a $G$-isomorphism with support $S_{wx}n_w S_x$ and
inverse supported on the inverse coset. Thus it suffices to
prove invertibility on $\lineH_{y,x}(1)$ for any generic pair.
Indeed, by composing a nonzero operator in $\lineH_{y,wx}(1)$
with $U_{w,x}$ we obtain a generator of $\lineH_{y,x}(w)$.

Invertibility follows from Lemma~\ref{lem:move} and the dimension
calculation. We include a second proof using only the preceding
support calculation and compact induction. In the same chamber
the inducing pairs are isomorphic on the same group. Assume first that
$x,y$ are in adjacent chambers of $\walls$ with common panel in $H$.
Choose $h$ in the open panel outside the fixed loci of those
$w\in W$ which do not fix $H$ pointwise. This is possible by
countability. By the weak root bounds we have $S_x,S_y\subseteq K_h$,
the compact enlarged fixer of $h$. Set
$X_i=\Ind_{S_i}^{K_h}\Lambda_i$ for $i=x,y$.

For $i,j\in\{x,y\}$, by induction in stages we identify
$\Hom_{K_h}(X_i,X_j)$ with the maps $\pro_i\to\pro_j$ supported
in $K_h$. Indeed the functions supported on $K_h$ constitute
the inducing copies of $X_i,X_j$, and an operator on these copies extends
by translation to each coset of $K_h$. The contributing labels
are exactly the $w$ fixing $h$, because $S_i,S_j\subset K_h$.
By faithfulness on the enlarged fiber, the stabilizer consists
of $1$ and possibly the reflection $s_H$.

If the reflection is absent, both $X_i$ have scalar endomorphisms
and are irreducible by compact semisimplicity. A nonzero map on
the identity double coset is therefore an isomorphism. If
$s=s_H\in W$, then $sx$ lies in the chamber of $y$, so we may
identify their inducing pairs. The map $U_{s,x}$ restricts to
an isomorphism $X_x\to X_y$. For a nonzero map $E:X_x\to X_y$
supported on $S_yS_x$, the endomorphism $U_{s,x}^{-1}E$ is nonzero
and has support in $S_x n_s^{-1}S_y S_x=S_x n_s^{-1}S_x$.
Here $n_s^{-1}S_y n_s=S_x$. This double coset misses $S_x$, so
the diagonal block at the identity coset of $K_h/S_x$ is zero.
By translation all diagonal blocks vanish, so the trace is zero.
The dimension of $\End_{K_h}(X_x)$ is two, so $X_x$ is a sum
of two inequivalent irreducibles, each once. The two scalars of
a nonzero trace-zero endomorphism on this sum must both be nonzero.
Thus $E$ is an isomorphism in this case too. Induce to $G$.

Finally join two chambers by a minimal gallery, obtained by a
segment between interior points chosen to avoid simultaneous
crossings of distinct hyperplanes. At a triple
$x,y,z$ with $y$ on such a gallery from $x$ to $z$, choose
regular $a$ refining $z-x$. No affine level changes sign twice.
In particular, if a root has equal values at $x$ and $z$, all
its affine levels have the same signs at $y$ as at the two
endpoints. Thus we may refine a tie in either direction, even
when $y$ is off the segment. By the root bounds we have
$S_y(a)\subseteq S_z(a)$ and
$S_y(-a)\subseteq S_x(-a)$, so
\begin{equation}\label{eq:nesting}
                 S_y=S_y(a)\jm S_y(-a)\subseteq S_zS_x .
\end{equation}
Consequently $S_zS_y S_x=S_zS_x$. Applying this equality to
successive prefixes, we see that the composite of the adjacent
isomorphisms is a nonzero operator on the required line. Since the line is
one-dimensional, all its nonzero members are isomorphisms.
\end{proof}

\section{Walls and the parameter calculation}\label{sec:walls}
For generic points $x,y$ write $d(x,y)$ for the number of hyperplanes
of $\walls$ separating them. A product of two lines denotes the
span of the products of their members.

\begin{lem}\label{lem:min}
If $d(z,uvx)=d(z,uy)+d(uy,uvx)$, then
\begin{equation}\label{eq:min}
          \lineH_{z,y}(u)\lineH_{y,x}(v)
                    =\lineH_{z,x}(uv).
\end{equation}
\end{lem}
\begin{proof}
First suppose $u=v=1$. By the distance equality, the chamber
of $y$ lies on a minimal gallery between those of $x$ and $z$. Thus
$S_y\subseteq S_zS_x$ by \eqref{eq:nesting}.
The product has support in $S_zS_x$ and is nonzero since both
operators are isomorphisms. In general its support is contained in
\[
  S_z n_u S_y n_v S_x=S_z S_{uy}S_{uvx} n_u n_v ,
\]
where the extra factor $S_{uvx}$ comes from conjugating $S_x$.
Apply the preceding inclusion to $z,uy,uvx$ and use
$n_u n_v\in n_{uv}\jm$. The equality now follows from
Proposition~\ref{prop:supp}.
\end{proof}

\subsection{One wall}
Let two full chambers meet in an open panel of $H\in\walls$.
Take $x,y$ in the two chambers satisfying \eqref{eq:vg}.
Choose $h$ in the panel avoiding the fixed loci of all
$w\in W$ which do not fix $H$ pointwise. This is possible
by countability, also when the panel is a point. Both $S_x$
and $S_y$ are contained in the compact enlarged fixer $K_h$
by the weak root bounds. An element of $W$ fixing $h$ is the
identity or the orthogonal reflection $s_H$ about $H$.
In particular, if $s_H\notin W$, $E_{x,y}E_{y,x}$ is scalar
by its support in $K_h$ and Proposition~\ref{prop:supp}.

Suppose $s=s_H\in W$. Write $R_x(s)$ for any nonzero member of
$\lineH_{x,x}(s)$. Its support belongs to $K_h$, so
\begin{equation}\label{eq:quad}
                    R_x(s)^2=c\,1+b\,R_x(s).
\end{equation}
The backtrack $E_{x,y}E_{y,x}$ is proportional to this square.
Indeed $sx$ lies in the chamber of $y$. We can identify the
objects there by maps with identity support in that chamber.
For $y=sx$ the two crossings are proportional to
$R_x(s)U_{s,x}^{-1}$ and $U_{s,x}R_x(s)$, respectively, by their
supports. We call $H$ \emph{relevant} if $s_H\in W$ and $b\ne0$.

This criterion is independent of panel. If $x'$ is adjacent to
$H$ on the same side as $x$, the two sequences
\[
                (x',x,sx),\qquad (x',sx',sx)
\]
are minimal. Indeed $H$ does not separate $x,x'$, and a reflection
across a bounding panel takes a chamber to its neighbor.
By Lemma~\ref{lem:min} we deduce
\[
        E_{x',x}R_x(s)\ \in\
                \C^\times R_{x'}(s)E_{x',x}.
\]
Thus the squares have nonzero linear term simultaneously.
Conjugation by $U_{s,x}$ covers the other side. By conjugating
with $U_{w,x}$, we also deduce $W$-invariance of the set $\rel$
of relevant walls, since the support lines are transported by $w$.
In particular every backtrack through an irrelevant wall is
a nonzero scalar.

\subsection{Finite computation of the parameter}
By induction in stages we identify the subalgebra supported in
$K_h$ with $\End_{K_h}(\Ind_{S_x}^{K_h}\Lambda_x)$.
When $s_H\in W$ it has dimension two by the support calculation.
The induced representation is finite dimensional and decomposes
as $\gamma_1\oplus\gamma_2$ with inequivalent irreducible
constituents, each once. Order their dimensions $d_1\ge d_2$.
The trace of $R_x(s)$ on this induction is zero because every
diagonal block on the coset decomposition vanishes. Its eigenvalues
$r_1,r_2$ on the two summands satisfy $d_1r_1+d_2r_2=0$ and
cannot both vanish because the operator is nonzero. Hence neither
vanishes. It follows that
\begin{equation}\label{eq:q}
 H\in\rel\ \Longleftrightarrow\ d_1>d_2,\qquad
                   q_H=\frac{d_1}{d_2}\quad(H\in\rel).
\end{equation}
Indeed $b=r_1+r_2$. When the dimensions differ, we normalize
$r_1=-1$ and deduce $r_2=q_H$ from the trace identity. This is the unique scaling for
which the roots are $-1$ and a real number $>1$. By the conjugacies
just proved, $q_H$ depends only on the $W$-orbit of $H$.
We thus recover the dimension formula of
\cite[Proposition~3.9.1]{AFMO} for neutral lifts.
All the compact-group calculations factor through finite quotients.

\subsection{Removing irrelevant walls}
Let $d_{\rm rel}$ count only the hyperplanes in $\rel$.
\begin{lem}\label{lem:rel}
Formula \eqref{eq:min} holds when its distance condition uses
$d_{\rm rel}$ in place of $d$.
\end{lem}
\begin{proof}
By Lemma~\ref{lem:min}, the product along a minimal full gallery
spans the line with label $1$ between its endpoints. We claim the
same for any gallery
crossing each relevant wall at most once. Choose points as in
\eqref{eq:vg} in its chambers. Steps within one chamber can be
absorbed by Lemma~\ref{lem:min}. In a nonminimal gallery take
the first step $A\to B$ decreasing full distance to the initial
chamber $C$. Its wall is repeated, so it is irrelevant.
The prefix ending at $A$ is minimal. Replace it, up to scalar,
by a minimal gallery from $C$ to $B$ followed by $B\to A$.
This is possible since the separating set for $C,A$ is the
separating set for $C,B$ together with the last wall. Use the
same object at both visits to $B$. The resulting backtrack is
scalar. Removing it shortens the gallery by two and leaves the
relevant crossings unchanged. The claim follows by induction.

For identity labels concatenate two minimal full galleries.
The relative distance equality is precisely the condition of
the claim. In general use the supported isomorphisms $U_{w,x}$.
By the support formula, transporting a line with label $1$ by
these maps preserves its label, and $U_{u,vx}U_{v,x}$ is
proportional to $U_{uv,x}$.
The product thus reduces to the identity-label computation for
the three points $z,uy,uvx$.
\end{proof}

\section{The presentation}\label{sec:pres}
Let $C$ be the chamber of $\rel$ containing our base point $x$.
Define
\[
  \Waf=\langle s_H:H\in\rel\rangle,\qquad
  \Omega=\Stab_W(C),\qquad \ell(w)=d_{\rm rel}(x,wx).
\]
Here $C$ may contain many chambers of $\walls$.
By invariance $\Waf$ is normal in $W$. We spell out the geometric
hypotheses of the reflection-group argument in the proofs of
\cite[Propositions~3.7.4 and~3.7.6]{AFMO}. Quotient $\tL$ by
the common kernel of the relevant normals, or equivalently choose
an orthogonal slice. Each generating reflection preserves this
slice and acts trivially in the discarded directions.
The reflection subgroup acts faithfully and properly on the slice
because $W$ acts properly on $\tL$. The locally finite arrangement
is stable under its generating reflections, and every wall has
infinitely many parallel translates by the full lattice from
$\A_M(k)$. These are the conditions of the affine reflection
theorem used in loc.\ cit.\ (Bourbaki, Chapters V, \S3.10 and
VI, \S2.5). Thus $\Waf$ is an affine Weyl group, acting simply
transitively on the relevant chambers. Its simple reflections
$S$ are the reflections in the walls of $C$, and $\ell$ on $\Waf$ is its Coxeter
length. In particular
\[
                         W=\Omega\ltimes\Waf .
\]
An empty arrangement means $\Waf=1$ and $\Omega=W$.

\subsection{Quadratic and braid relations}
We follow \cite[Lemma~3.10.1 and Corollary~3.10.2]{AFMO}.
For $s=s_H\in S$, choose $y$ in $C$ in a full chamber adjacent to
$H$, with $y$ satisfying \eqref{eq:vg}. This is possible
by taking an open part of the panel away from the other full walls.
The two paths $(y,x,sx)$ and $(y,sy,sx)$ each cross just one
relevant wall. By Lemma~\ref{lem:rel}, the $s$-lines at $x,y$
are conjugate by $E_{y,x}$. Consequently there is a unique
$T_s\in\lineH_{x,x}(s)$ normalized by
\[
              (T_s+1)(T_s-q_s)=0,\qquad q_s=q_H>1 .
\]
Uniqueness uses the two eigenvalues, since interchanging them by
scaling would replace $q_s$ by $q_s^{-1}$.

Suppose $s,t\in S$ are distinct and $st$ has finite order $m$. Let $h$ be
the alternating word starting with $t$ of length $m-1$, and let
$T_h$ for the moment denote that particular product. Set $s'=t$
if $m$ is odd and $s'=s$ if $m$ is even. The two words $sh=hs'$
are reduced, so $T_s T_h$ and $T_hT_{s'}$ lie in the same line
by Lemma~\ref{lem:rel}. Thus $T_h^{-1}T_sT_h$ is proportional
to $T_{s'}$ and satisfies the quadratic relation for $q_s$.
By uniqueness of the normalization we deduce
$T_h^{-1}T_sT_h=T_{s'}$ and $q_s=q_{s'}$. This is precisely
the braid relation. By the reduced-word theorem for Coxeter
groups we may now define $T_w$ independently of the choice of
reduced expression for every $w\in\Waf$. These products
lie on distinct support lines, so the resulting copy of
$\Haf$ is faithful.

\subsection{Length zero and the twist}
For $\omega\in\Omega$ choose a nonzero $B_\omega$ on its line
with $B_1=1$. The convolution adjoint sends each line to the
inverse line. By Lemma~\ref{lem:rel}, $B_\omega^* B_\omega$ is
a scalar, positive by the invariant inner product on compact
induction. Rescale to make $B_\omega$ unitary. Then
\[
 B_\omega B_{\omega'}=\mu(\omega,\omega')B_{\omega\omega'},
 \qquad B_\omega T_s B_\omega^{-1}=T_{\omega s\omega^{-1}} .
\]
The first formula follows by length additivity. By associativity
and unitarity we deduce that $\mu$ is a normalized unitary
$2$-cocycle. The second formula follows from length additivity
and uniqueness of normalization. Changing
unitary choices multiplies $\mu$ by a coboundary.
Since $W=\Omega\ltimes\Waf$, the products $B_\omega T_w$,
$\omega\in\Omega$ and $w\in\Waf$, span the distinct lines
$\lineH_{x,x}(\omega w)$, each exactly once. Hence the map
\[
  \C_\mu[\Omega]\ltimes\Haf\longrightarrow\cH(G,S_x,\Lambda_x),
       \qquad [\omega]\otimes T_w\longmapsto B_\omega T_w
\]
is an algebra isomorphism, as asserted in \eqref{eq:main}.

\subsection{Passage to the common cover}
Consider the common cover $(J,\lambda)$ constructed in
\cite[Lemma~13.1 and \S14]{ET}. Write $J_M=J\cap M$ and
$\lambda_M=\lambda|_{J_M}$. We have $J\subseteq S_x$ and
\[
  \Ind_{J_M}^{\jm}\lambda_M\simeq\lm,\qquad
  \Ind_J^{S_x}\lambda\simeq\Lambda_x .
\]
Choose the second identification. By induction in stages we obtain
an isomorphism $A\colon\cI_J^G\lambda\to\pro_x$. By conjugation
$D\mapsto ADA^{-1}$ we identify the two endomorphism algebras.
The last assertion of Theorem~\ref{thm:main} follows by the
same argument for any pair satisfying the second induction
identity. This completes the proof of the theorem.

\section{Rank one and the computation of the presentation}\label{sec:examples}
\begin{cor}[Maximal Levis of symplectic groups]\label{cor:sp}
In Theorem~\ref{thm:main}, take
\[
 G=\mathrm{Sp}_{2n}(k),\qquad
 M=\GL_d(k)\times\mathrm{Sp}_{2(n-d)}(k),\quad 1\le d\le n .
\]
Then the scalar twist in \eqref{eq:main} can be removed. The
possibilities are the group algebra of $\Z$ or of the infinite
dihedral group, or an affine Hecke algebra of type
$\widetilde A_1$ with a possible extension by an involution
exchanging the two simple generators. In the last case the
parameters of the exchanged generators are equal.
\end{cor}
\begin{proof}
The enlarged fiber is a line. By \eqref{eq:W}, $W$ acts faithfully
as a discrete isometry group with a full translation lattice.
It is infinite cyclic if it contains only translations, and
infinite dihedral otherwise. If $\rel$ is empty then $\Omega=W$.
For the cyclic case choose the powers of one lift. For the
dihedral case use its presentation as the free product of two
groups of order two. Scale the two generating lifts so that
their squares are one. There is no further relation to impose,
so in both cases the cocycle is a coboundary.

If $\rel$ is nonempty, by lattice translation we obtain infinitely
many relevant points in both directions. The stabilizer of a complementary
interval is trivial or generated by the reflection in its midpoint.
Again we can remove the twist by scaling. The reflections at the
two ends generate the infinite dihedral affine Weyl group.
Any midpoint reflection exchanges them and preserves their parameters.
\end{proof}
This conclusion uses only the dimension of the fiber and the
faithful action, so it applies also in residue characteristic two.

\subsection{A split rank-one example}
Let $G=\mathrm{SL}_2(k)$, $M$ the split diagonal torus and
$\rho=1$. Then $\lm=1$ on $\mathbf M(\mathfrak o_k)$. In the interior
of a base alcove the compact group $S_x$ is the Iwahori subgroup,
and the neutral lift is trivial. By inducing to either vertex fixer we obtain
the permutation representation on the projective line over the
residue field $\mathbb F_q$. The permutation representation has one
constant summand and one irreducible augmentation summand of
dimension $q$, since the action is doubly transitive. Thus both
walls are relevant, with $q_{s_0}=q_{s_1}=q$. The normalizer
modulo $\mathbf M(\mathfrak o_k)$ is the infinite dihedral group generated
by the two endpoint reflections, so $\Omega=1$. We recover
the affine Hecke algebra of type $\widetilde A_1$ also for $q$ even.

\subsection{Computing the defining data}
For a fixed compact Levi type $(\jm,\lm)$, we first compute $W$
by \eqref{eq:W}. The translations from $\A_M(k)$ form a lattice
$L$ of finite index in the affine image of $\cN_0$ and preserve
$\lm$. Thus we need only test $ {}^n\lm\simeq\lm$ for a finite
set of representatives modulo $L$ and the pointwise fixer. Each
test takes place on a finite quotient of $\jm$.

There are finitely many panels modulo $L$. For each wall $H$ we
first check whether $s_H\in W$. If so, we determine relevance
and the parameter by \eqref{eq:q}. Equivalently, if $b\ne0$
in \eqref{eq:quad}, then $q_H$ is the unique solution $q_H>1$ of
\[
                 \frac{(q_H-1)^2}{q_H}=\frac{b^2}{c}.
\]
Indeed $c=-r_1r_2\ne0$ and the right side is invariant under
rescaling, so we may take $r_1=-1$ and $r_2=q_H$. We read off
$S$ from the walls of the relevant chamber containing $x$ and
$\Omega$ from its stabilizer in $W$.

To compute $\mu(\omega,\omega')$ we compare the kernels of
$B_\omega B_{\omega'}$ and $B_{\omega\omega'}$ at
$n_{\omega\omega'}$, using any matrix entry nonzero for the
second kernel. The convolution is a finite sum. Even when
$\Omega$ is infinite, only finitely many scalars are needed.
Indeed $L_0=L\cap\Omega$ is normal of finite index in $\Omega$.
It consists of the translations in $L$ parallel to every relevant
wall, since all powers of a translation preserving the chamber
must preserve its side of each wall.

Choose unitary lifts of an ordered basis of $L_0$ and of
representatives for $\Omega/L_0$. Write each element uniquely
as a product of basis powers in order followed by one representative.
By multiplying the lifts in this order we fix a generator on
each line. To multiply two such products it suffices to know
the scalars in the commutations of basis lifts, their conjugates
by representatives and the products of two representatives.
Independence of the order of rewriting follows from associativity.

This calculation uses the compact Levi type. A constituent on
$N_M$ alone need not determine the Bernstein component. In general
we make no assertion that the twist is trivial or that the
parameters are powers of the residue field cardinality.

\end{document}